\documentclass[11pt]{article}

\usepackage[T1]{fontenc}

\usepackage{geometry,setspace}
\usepackage{times}
\usepackage{graphicx}
\graphicspath{{Figures/}}
\usepackage{bm}
\usepackage{amssymb,amsmath,amsthm}
\usepackage{booktabs}
\usepackage{todonotes}
\usepackage{bbm}
\usepackage{caption}
\usepackage{url}
\usepackage{multirow}
\usepackage[authoryear]{natbib}
\usepackage{authblk}

\renewcommand{\leq}{\leqslant}
\renewcommand{\geq}{\geqslant}
\renewcommand{\le}{\leqslant}
\renewcommand{\ge}{\geqslant}

\newtheorem{proposition}{Proposition}
\newtheorem{theorem}{Theorem}

\newtheorem{lemma}{Lemma}

\newtheorem{definition}{Definition}
\newtheorem{remark}{Remark}
\newtheorem{example}{Example}

\usepackage{comment}
\usepackage{hyperref}

\begin{document}

\author[1,2]{Aibat Kossumov\thanks{Corresponding author: \texttt{aibat.kossumov@mail.mcgill.ca}}}
\author[1]{Johanna G. Nešlehová\thanks{\texttt{johanna.neslehova@mcgill.ca}}}
\author[2]{Marek Omelka\thanks{\texttt{omelka@karlin.mff.cuni.cz}}}

\affil[1]{Department of Mathematics and Statistics, McGill University, Montréal, Canada}
\affil[2]{Department of Probability and Mathematical Statistics, Faculty of Mathematics and Physics, Charles University, Prague, Czech Republic}

\date{}

\title{Characterization of Copulas by Basis Coefficients}

\maketitle

\abstract{
A novel characterization of copulas in arbitrary dimensions through the so-called basis coefficients is established without imposing any assumptions on the copula itself. The proof is obtained by adapting techniques from the theory of moment problems. Basis coefficients have recently attracted attention in the literature due to their various applications, for example in modeling and measuring non-monotonic dependencies, testing the equality of copulas, and testing independence.
}







\maketitle


\section{Introduction}

Copulas are distribution functions on the unit hypercube $[0,1]^d$ whose margins are standard uniform. Their importance in statistical modelling and data analysis lies in Sklar's representation theorem \citep{Sklar:1959} which stipulates that any joint distribution function $F$ with margins $F_1,\dots, F_d$ can be  expressed, for any $x_1,\dots, x_d \in \mathbb{R}$, as 
\begin{equation}\label{eq:cop}
F(x_1,\dots, x_d) = C\{F_1(x_1),\dots, F_d(x_d)\}
\end{equation}
in terms of a copula $C$. If the margins $F_1,\dots, F_d$ are continuous,~$C$~is unique and can be interpreted as the functional description of the underlying dependence structure. Conversely, versatile multivariate models can be constructed by combining parametric copula families with univariate margins via the right-hand side of \eqref{eq:cop}; see, e.g., \cite{Joe:2015}. 

Because copulas are supported on the unit hypercube, orthonormal bases of the space~$\mathcal{L}^2([0,1], \lambda_{1})$ of square-integrable functions with respect to the Lebesgue measure $\lambda_{1}$ on $[0,1]$, notably shifted Legendre polynomials $\{\Lambda_j, j \in \mathbb{N}_0\}$, can be used to expand a square-integrable copula density $c$ as
\begin{equation}\label{eq:Legendre_expansion_of_copula_density_c}
c(u_1,\dots, u_d) = \sum_{\mathbf{j} \in \mathbb{N}_{0}^{d}} \rho_{\mathbf{j}}^{\Lambda}(C) \prod_{k=1}^{d} \Lambda_{j_{k}}(u_{k}),
\end{equation}
where $\mathbf{j} = (j_1,\dots, j_d) \in \mathbb{N}_{0}^{d}$ and 
\[
 \rho_{\mathbf{j}}^{\Lambda}(C) = \mathbb{E} \Bigl\{\prod_{k=1}^{d} \Lambda_{j_{k}}(U_{k})\Bigr\}
\]
in terms of a random vector $(U_1,\dots, U_d)$ distributed as the copula~$C$ with Lebesgue density $c$. This expansion converges in  $\mathcal{L}^{2}([0,1]^{d},\lambda_d)$ and can serve various purposes. For example,
\cite{Kallenberg:2009} used copula density expansions with respect to shifted Legendre polynomials to construct new families and estimate the copula density in the bivariate case; \cite{NgounouBakamPommeret2024,NgounouBakam/Pommeret:2025} developed non-parametric estimators of the copula and its density in the multivariate case and tests of equality of copulas of $K$ independent multivariate samples based on the coefficients $\rho_{\mathbf{j}}^{\Lambda}(C)$. In the bivariate case, these coefficients also appear in the tests of independence devised by \cite{KallenbergLedwina1999}, or, albeit somewhat disguised, under the name LP-comeans in \cite{Mukhopadhyay/Parzen:2020}. Recently, again in the bivariate setting, \cite{McNeilNeslehovaSmith2026} recognized that  $\rho_{\mathbf{j}}^{\Lambda}(C)$ for $j_1 > 1$ or $j_2 > 1$ measures non-monotonic association and studied its properties extensively.

The condition that the copula density $c$ is square-integrable, used in \eqref{eq:Legendre_expansion_of_copula_density_c}, is however fairly limitative. For example, as shown in Theorem~3.3 of \cite{Beare2010}, copulas with square-integrable densities cannot capture tail dependence. Interestingly, in their Proposition~1, \cite{NgounouBakamPommeret2024} state that the sequence $(\rho_{\boldsymbol{j}}^{\Lambda}(C))_{\boldsymbol{j} \in \mathbb{N}_{0}^{d}}$ uniquely determines the corresponding copula without requiring square-integrability of the copula density or even its existence. The reason behind is that~$\Lambda_j$ are polynomials, so that the Legendre coefficients $\rho_{\mathbf{j}}^{\Lambda}(C)$, $\boldsymbol{j} \in \mathbb{N}_{0}^{d}$, are uniquely determined by the moments $\mathbb{E} (U_{1}^{j_{1}}\dotsm U_{d}^{j_{d}})$, $\boldsymbol{j} \in \mathbb{N}_{0}^{d}$, where $(U_1,\dots, U_d)$ has distribution function $C$, and vice versa. This intimately relates the question of whether the sequence of coefficients $(\rho_{\boldsymbol{j}}^{\Lambda}(C) : \boldsymbol{j} \in \mathbb{N}_{0}^{d})$ uniquely determines~$C$ to the moment problem, which has a long and rich history across different areas of mathematics, dating back to its initial formulation by \cite{Stieltjes1894, Stieltjes1895}; see for example \cite{Landau1987}. Because copulas have a bounded support, the sequence of moments determines $C$ uniquely; see, e.g., \cite{Kleiber/Stoyanov:2013} or Proposition~12.17 in the comprehensive book by \cite{Schmudgen2017}, leading to the conclusion in Proposition~1 of \cite{NgounouBakamPommeret2024}.

In this paper, we show that the characterization of a copula through the coefficients $(\rho_{\boldsymbol{j}}^{\Lambda}(C) : \boldsymbol{j} \in \mathbb{N}_{0}^{d})$ is not specific to the system of shifted Legendre polynomials. We prove that for any complete orthonormal basis $\mathcal{B} = \{B_j, j \in \mathbb{N}_0\}$ of $\mathcal{L}^2([0,1], \lambda_{1})$ consisting of $2(d-1)$-integrable functions with $B_0 \equiv 1$, the  basis coefficients
\[
 \rho_{\mathbf{j}}^{\mathcal{B}}(C) = \mathbb{E} \Bigl\{\prod_{k=1}^{d} B_{j_{k}}(U_{k})\Bigr\}, \quad \boldsymbol{j} \in \mathbb{N}_{0}^{d}
\]
determine the copula $C$ uniquely, where again $(U_1,\dots, U_d)$ is a random vector with distribution function $C$. To this end, we adapt the technique used in Theorem~3 of \cite{Petersen1982}. Apart from theoretical interest, our result has practical implications for measuring non-monotonic dependence. For example, \cite{McNeilNeslehovaSmith2026} showed that in the bivariate case, basis coefficients are effective tools for capturing arbitrary non-monotonic patterns. Such complex dependencies are less familiar than monotonic association, but nonetheless arise frequently in a wide range of applications, including finance \citep{BladtMcNeil2022}, political science \citep{Fukomoto2024}, or ecology \citep{Chaudhary2016}. The work of \cite{McNeilNeslehovaSmith2026} illustrates that, in the bivariate setting, choosing alternative orthonormal systems such as cosine functions can lead to more tractable basis coefficients. In particular, Example~11 of \cite{McNeilNeslehovaSmith2026} shows that the cosine correlation coefficients attain the bounds $\pm 1$, an appealing property that does not necessarily hold for Legendre coefficients. Measuring dependence in higher dimensions is more complicated and goes beyond the scope of this short note, but we close our paper by explaining how basis coefficients relate to the multivariate generalization of Spearman's rho introduced by \cite{Joe1990} when $\boldsymbol{j} = (1,\dots, 1)$. We also derive an alternative representation of~$\rho_{\boldsymbol{j}}^{\mathcal{B}}$ that facilitates its numerical computation, thereby extending Proposition~1 of \cite{McNeilNeslehovaSmith2026} to higher dimensions.
 
\section{Basis Coefficients}\label{sec:Basis Coefficients}
Throughout, for $p \in [1,\infty), d \in \mathbb{N}$, and a Borel probability measure $\mu$ on $[0,1]^d$, we denote by $\mathcal{L}^{p}([0,1]^d,\mu)$ the space of real measurable functions $f$ on $[0,1]^d$ such that
\begin{equation*}
  \|f\|_{\mathcal{L}^{p}(\mu)} := \left( \int_{[0,1]^d} |f(\mathbf{u})|^{p} d\mu(\mathbf{u}) \right)^{1/p} < \infty.
\end{equation*}
For $p=\infty$, we denote by $\mathcal{L}^{\infty}([0,1]^d,\mu)$ the space of $\mu$-essentially bounded measurable functions $f$ on $[0,1]^d$, that is,
\begin{equation*}
  \|f\|_{\mathcal{L}^{\infty}(\mu)} := \inf_{\alpha \ge 0}\bigl\{|f(\mathbf{u})| \leq \alpha \text{ for $\mu$-almost every } \mathbf{u} \in [0,1]^d \bigr\} < \infty.
\end{equation*}
In particular, $\mathcal{L}^{p}([0,1]^d,\lambda_d)$ denotes the usual $L^{p}$-space on $[0,1]^{d}$ with respect to Lebesgue measure $\lambda_{d}$, equipped with the norm $\|\cdot\|_{\mathcal{L}^{p}(\lambda_{d})}$. We use bold lowercase and uppercase letters to denote deterministic and random vectors in dimension $d$, respectively; for example, $\boldsymbol{x} = (x_1,\dots, x_d)$ and $\boldsymbol{X} = (X_1,\dots, X_d)$. We denote the set of all $d$-dimensional copulas by~$\mathcal{C}_{\text{cop}}^{d}$. Finally, we define $\mathbb{N}_{*}^{d} := \mathbb{N}_{0}^{d}\setminus \{\mathbf{0}\}$.

 The definition below extends the notion of a correlation basis of \cite{McNeilNeslehovaSmith2026} to higher dimensions, specifying conditions on a complete orthonormal system in $\mathcal{L}^2([0,1], \lambda_{1})$ that will be needed throughout this paper.

\begin{definition} \label{def:correlation_basis}[Correlation basis] A correlation basis is a complete orthonormal system $\mathcal{B} = \{B_j,\, j \in \mathbb{N}_0\}$ of functions $B_j$ in~$\mathcal{L}^2([0,1], \lambda_{1})$ with respect to a unit weight function such that $B_0(u) = 1$ for all $u \in [0,1]$. A correlation basis is called $m$-integrable for some $m \in \mathbb{N}$ if for all $j \in \mathbb{N}_0$ the $j$th basis function $B_j$ is $m$-integrable.
\end{definition}

\begin{remark}
The role of the $m$-integrability condition will become clear below.
For example, Remark~\ref{rem:d-integrability} uses $m=d$. Moreover, Theorem~\ref{theorem:copula characterisation}
assumes the basis to be $2(d-1)$-integrable because it relies on Proposition~\ref{proposition:Hd is dense in L1}, the proof of which requires $2(d-1)$-integrability. We deliberately work with $\mathcal{L}^2([0,1], \lambda_{1})$ because it is a Hilbert space, in contrast to $\mathcal{L}^m([0,1], \lambda_{1})$ where $m \neq 2$.  Note also that by H\"older's inequality, an $m$-integrable correlation basis is automatically $\ell$-integrable for any $1\le \ell \le m$.
\end{remark}

Classical examples of correlation bases include the shifted Legendre polynomials $\Lambda$, as well as the cosine and Fourier bases; see, for example, \cite{McNeilNeslehovaSmith2026}. 

Definition~\ref{def:basis_coeff} below formally introduces basis coefficients announced in the Introduction. We do so in an arbitrary dimension and with respect to an arbitrary correlation basis, thereby extending the coefficients considered by \cite{NgounouBakamPommeret2024} and the basis correlations of \cite{McNeilNeslehovaSmith2026}.

\begin{definition}[Basis Coefficient]\label{def:basis_coeff}
    Let $C \in \mathcal{C}_{\text{cop}}^{d}$ be an arbitrary $d$-dimensional copula, $\boldsymbol{U}=(U_{1}, \ldots, U_{d})$ be a random vector with distribution function $C$, and 
 $\mathcal{B}$ be a $d$-integrable correlation basis. 
 For any $\mathbf{j} = (j_{1}, \ldots, j_{d}) \in \mathbb{N}_{*}^{d}$, the basis coefficient of order $\mathbf{j}$ with respect to the correlation basis $\mathcal{B}$ is defined as
    \begin{equation*}
        \rho_{\mathbf{j}}^{\mathcal{B}}(C) =  \rho_{\mathbf{j}}^{\mathcal{B}}(\boldsymbol{U}) = \mathbb{E}\left[ \prod_{k=1}^{d} B_{j_{k}}(U_{k})\right] = \int_{[0,1]^{d}} \prod_{k=1}^{d} B_{j_{k}}(u_{k}) dC(\mathbf{u}).
    \end{equation*}
\end{definition}

\begin{remark}\label{rem:d-integrability}
In dimension $2$,  $d$-integrability of the basis functions is automatic because $B_j \in \mathcal{L}^2([0,1],\lambda_1)$. Otherwise, it needs to be imposed in order to guarantee that the basis coefficients of all orders are well defined. Indeed, by H\"older's inequality for finite products, see, e.g., \citep[Corollary 2.11.5]{Bogachev2007}, it holds that 
\[
|\rho_{\mathbf{j}}^{\mathcal{B}}(C)| \le \prod_{k=1}^d  \Biggl(\int_0^1 B_{j_k}^d(u) du\Biggr)^{1/d} < \infty.
\]
We also note that if $C$ is arbitrary, $d$-integrability of the basis functions is in fact necessary. To see why, set $\mathbf{j}=(j,\dots, j)$ for some $j\in\mathbb{N}$ and $C=M$, the Fr\'echet--Hoeffding comonotonicity copula $M$ given, for any $u_1,\dots, u_d \in [0,1]^{d}$, by $M(u_1,\dots, u_d) = \min(u_1,\dots,u_d)$. If $(U_{1}, \ldots, U_{d}) \sim M$, then $U_{1} = \dots =U_{d}$ almost surely. Hence,
\[
\rho_{\mathbf{j}}^{\mathcal{B}}(M) = \mathbb{E} \Bigl(B_j^d(U_{1}) \Bigr) = \int_0^1 B_j^d(u) du.
\]
The $d$-integrability assumption is not very restrictive in practical applications, since $\mathcal{B}$ typically consists of functions that are bounded or even continuous on $[0,1]$ and hence $m$-integrable for any $m \in \mathbb{N}$; see, for example, the Legendre, cosine, and Fourier bases considered by \citet{McNeilNeslehovaSmith2026}.
\end{remark}

The initial motivation for introducing the basis coefficients is that they can be used to expand square-integrable copula densities, as follows.
\begin{lemma}\label{lemma:mean-square convergent representation of c}
Let $\mathcal{B}$ be a correlation basis. Suppose that $(U_{1}, \ldots, U_{d})$ is a random vector distributed as a copula $C$ with Lebesgue density $c$ such that $\int_{[0,1]^{d}} c^{2}(\mathbf{u}) d\mathbf{u} < \infty$. Then the copula density~$c$ has the following expansion in $\mathcal{L}^{2}([0,1]^{d},\lambda_{d})$ sense
\begin{equation*}
c(\mathbf{u}) = 1 + \sum_{\mathbf{j} \in \mathbb{N}_{*}^{d}} \rho_{\mathbf{j}}^{\mathcal{B}}(C) \prod_{k=1}^{d} B_{j_{k}}(u_{k}).
\end{equation*}
\end{lemma}
\begin{proof}
    Since $\mathcal{B}$ is a complete orthonormal system in $\mathcal{L}^{2}([0,1], \lambda_{1})$, extension~(iii) that follows Theorem 4.1 of \cite{Folland1992} implies that $\{ \prod_{k=1}^{d} B_{j_{k}} : \mathbf{j} \in \mathbb{N}_{0}^{d}\}$
    forms a complete orthonormal system in~$\mathcal{L}^{2}([0,1]^{d}, \lambda_{d})$. Consequently, by Theorem 5.27(c) of \cite{Folland1999}, every square-integrable copula density $c$ has the following $\mathcal{L}^{2}([0,1]^{d}, \lambda_{d})$-convergent expansion
    \begin{equation*}
        c(\mathbf{u}) = \sum_{\mathbf{j} \in \mathbb{N}_{0}^{d}} a_{\mathbf{j}} \prod_{k=1}^{d} B_{j_{k}}(u_{k}),
    \end{equation*}
    where
    \begin{equation*}
    a_{\mathbf{j}} = \int_{[0,1]^{d}} \prod_{k=1}^{d} B_{j_{k}}(u_{k})c(\mathbf{u})d\mathbf{u}  = \begin{cases}
  1, & \quad \text{if } \quad \mathbf{j} = \mathbf{0}, \\
  \rho_{\mathbf{j}}^{\mathcal{B}}(C), & \quad\text{otherwise}. \end{cases} 
    \end{equation*}
\end{proof}
\begin{remark}The argument in the proof of Lemma~\ref{lemma:mean-square convergent representation of c} does not require $d$-integrability of the correlation basis; it works for any complete orthonormal system $\mathcal{B} = \{B_j,\, j \in \mathbb{N}_0\}$ in~$\mathcal{L}^2([0,1], \lambda_{1})$ with respect to a unit weight function such that $B_0 \equiv 1$. The basis coefficients are well-defined because, under the assumption that the copula $C$ has a square-integrable density~$c$, each basis coefficient satisfies
\begin{equation}\label{eq:basis-coefficient-through-copula-density}
    \rho_{\mathbf{j}}^{\mathcal{B}}(C) =  \int_{[0,1]^{d}} \prod_{k=1}^{d} B_{j_{k}}(u_{k}) c(\mathbf{u}) d\mathbf{u}.
\end{equation}
H\"older's inequality then gives the following upper bound:
\begin{align*}
& |\rho_{\mathbf{j}}^{\mathcal{B}}(C)| \le \sqrt{\int_{[0,1]^d}c^2(\mathbf{u}) d\mathbf{u} \cdot \prod_{k=1}^d\int_0^1 B_{j_k}^2(u_k) d u_k}  = \sqrt{\int_{[0,1]^d}c^2(\mathbf{u}) d\mathbf{u}} < \infty,
\end{align*}
where the equality follows from the orthonormality of \(\mathcal{B}\). This upper bound on $|\rho_{\mathbf{j}}^{\mathcal{B}}(C)|$ however only works for copulas with square-integrable Lebesgue densities.
\end{remark}

Lemma~\ref{lemma:mean-square convergent representation of c} shows that the basis coefficients~$\{\rho_{\mathbf{j}}^{\mathcal{B}}(C)\}_{\mathbf{j}\in\mathbb{N}_{*}^{d}}$ provide a representation of the dependence structure encoded in the copula density $c$. However, as discussed in the Introduction, the assumption of square-integrability of $c$ is rather restrictive as it excludes many important copula families with tail dependence, notably the Clayton, Gumbel and $t$-copulas. In this paper, we show that basis coefficients uniquely determine the underlying copula without any additional assumptions on the copula itself. More precisely, the following theorem shows that the sequence of basis coefficients completely characterizes any copula.
\begin{theorem}\label{theorem:copula characterisation}
    Let $\mathcal{B}$ be a $2(d-1)$-integrable correlation basis and let $(\rho_{\mathbf{j}}^{\mathcal{B}}(C))_{\mathbf{j}\in \mathbb{N}_{*}^{d}}$ and $({\rho}_{\mathbf{j}}^{\mathcal{B}}(\widetilde{C}))_{\mathbf{j} \in \mathbb{N}_{*}^{d}}$ be two sequences of basis coefficients associated with the copulas $C$ and $\widetilde{C}$, respectively. Then 
    \begin{equation*}
     \forall\, \mathbf{j} \in \mathbb{N}_{*}^{d} \quad   \rho_{\mathbf{j}}^{\mathcal{B}}(C) = \rho_{\mathbf{j}}^{\mathcal{B}}(\widetilde{C})   \iff C = \widetilde{C}.
    \end{equation*}
\end{theorem}
The implication from right to left is immediate. In the next section, we prove the converse implication. Note that, by Definition~\ref{def:correlation_basis}, a correlation basis $\mathcal{B}$ is already assumed to be $2$-integrable. Thus, in the bivariate case, Theorem~\ref{theorem:copula characterisation} imposes no additional integrability assumption on $\mathcal{B}$.

We close this section with an observation that is independent of Theorem~\ref{theorem:copula characterisation} and can be used to calculate basis coefficients in practice. The integral expression of the basis coefficients in Definition~\ref{def:basis_coeff} is typically not easy to evaluate, even if $C$ has a Lebesgue density $c$, in which case representation~\eqref{eq:basis-coefficient-through-copula-density} applies. The latter is not necessarily well suited for numerical integration because many commonly used copula families have unbounded densities. We thus derive an alternative representation of~$\rho_{\mathbf{j}}^{\mathcal{B}}(C)$ in Proposition~\ref{proposition:per-partes} below, which is valid for every copula~$C$, including copulas that do not admit a density; see Proposition~\ref{proposition:rho1^Omega M} in the Appendix for an example. Since copulas are bounded functions, this alternative expression often leads to more efficient and numerically stable computation of the basis coefficients~$\rho_{\mathbf{j}}^{\mathcal{B}}(C)$. These advantages are particularly pronounced in the presence of strong tail dependence.
\begin{proposition}\label{proposition:per-partes}
 Let $\mathcal{B}$ be a correlation basis whose elements are continuously differentiable on $(0,1)$. Let $C \in \mathcal{C}_{\text{cop}}^{d}$ 
  be an arbitrary copula and $(U_1,\dots, U_d)$ a random vector distributed as $C$. Then, for $\mathbf{j} = (j_{1}, \ldots, j_{d}) \in \mathbb{N}_{*}^{d}$, the basis coefficient $ \rho_{\mathbf{j}}^{\mathcal{B}}(C)$  of order $\mathbf{j}$ is given by
    \begin{align*}
        \sum_{\substack{ I \subseteq \{1,\ldots,d\}\\ I \neq \emptyset }} (-1)^{|I|} \prod_{k \notin I} B_{j_{k}}(1) \int_{[0,1]^{|I|}} \left( C_{I}(\mathbf{u}_{I}) - \prod_{k \in I} u_{k} \right) \prod_{k \in I} B_{j_{k}}'(u_{k}) d \mathbf{u}_{I},
    \end{align*}
    where $C_{I}$ denotes the distribution function of $(U_{k}: k \in I)$, $\mathbf{u}_{I} = (u_{k}: k \in I)$, and $|I|$ is the cardinality of the set $I$. 
\end{proposition}
\begin{proof}
The proof relies on Proposition~3 of \cite{RadulovicWegkampZhao2017}. Since every element of $\mathcal{B}$ is continuously differentiable, Proposition~14 on p.~62 of \cite{Owen2005} implies that the function $\prod_{k=1}^{d}B_{j_{k}}$ has a bounded Hardy-Krause variation. By Theorem~3(a) of \cite{AistleitnerDick2015}, the function $\prod_{k=1}^{d}B_{j_{k}}$ induces a unique signed Borel measure $\nu$ on $[0,1]^{d}$ with 
\begin{equation*}
    \prod_{k=1}^{d}B_{j_{k}}(u_{k}) = \nu([\mathbf{0}, \mathbf{u}]), \quad \mathbf{u} \in [0,1]^{d}.
\end{equation*}
 Let $\Pi$ denote the independence copula, viz. $\Pi(\boldsymbol{u}) = \prod_{i=1}^d u_i$. The function $C-\Pi$ is clearly coordinatewise continuous. Let $\mu_C$ and $\mu_\Pi$ be the probability measures associated with copulas $C$ and $\Pi$, respectively, and set $\eta=\mu_C-\mu_\Pi$. Since $\eta$ is a finite signed Borel measure and $(C-\Pi)(\mathbf{u})=\eta([0,\mathbf{u}])$, Theorem~3(b) of \cite{AistleitnerDick2015} implies that the function $C-\Pi$ has bounded Hardy-Krause variation. 
 Since $C(\mathbf{u}) - \Pi(\mathbf{u}) = 0$ whenever $u_{k} = 0$ for some $k \in \{1, \ldots, d\}$, and $C(\mathbf{1}) - \Pi(\mathbf{1}) = 0,$ Proposition~3 of \cite{RadulovicWegkampZhao2017} yields that 
\begin{align}
& \int_{[0,1]^{d}} \prod_{k=1}^{d} B_{j_{k}}(u_{k}) d(C-\Pi)(\mathbf{u}) = \label{step1:radulovic} \\ 
& \sum_{\substack{ I \subseteq \{1,\ldots,d\}\\ I \neq \emptyset }} (-1)^{|I|} \int_{[0,1]^{|I|}} \Big( C(\mathbf{u}_{I}; \mathbf{1}_{-I}) - \Pi(\mathbf{u}_{I}; \mathbf{1}_{-I}) \Big) d \nu(\mathbf{u}_{I}; \mathbf{1}_{-I}), \nonumber    
\end{align}
where $(\mathbf{u}_{I}; \mathbf{1}_{-I})$ denotes the vector whose $k$-th coordinate equals~$u_{k}$ if~$k \in I$ and~$1$ otherwise. Since each function $B_{j_{k}}$ has a bounded Hardy-Krause variation, there exists a unique signed Borel measures $\nu_{j_{k}}$ on $[0,1]$ such that $B_{j_{k}}(u_{k}) = \nu_{j_{k}}([0,u_{k}])$ for $u_{k} \in [0,1]$. By uniqueness of $\nu$, it follows that $\nu \equiv \prod_{k=1}^{d} \nu_{j_{k}}$ on the Borel subsets of $[0,1]^{d}$. Therefore, for every non-empty subset $I \subseteq \{1, \ldots, d\}$ 
\begin{align}
& \int_{[0,1]^{|I|}} \Big( C(\mathbf{u}_{I}; \mathbf{1}_{-I}) - \Pi(\mathbf{u}_{I}; \mathbf{1}_{-I}) \Big) d \nu(\mathbf{u}_{I}; \mathbf{1}_{-I}) \nonumber \\
& = \int_{[0,1]^{|I|}} \Big( C(\mathbf{u}_{I}; \mathbf{1}_{-I}) - \Pi(\mathbf{u}_{I}; \mathbf{1}_{-I}) \Big) d \left[\prod_{k=1}^{d} \nu_{j_{k}}\right](\mathbf{u}_{I}; \mathbf{1}_{-I}) \nonumber \displaybreak[4] \\
& = \prod_{k \notin I} B_{j_{k}}(1) \int_{[0,1]^{|I|}} \Big( C_{I}(\mathbf{u}_{I}) - \prod_{k \in I} u_{k} \Big) d \left[\prod_{k\in I} \nu_{j_{k}} \right](\mathbf{u}_{I}) \nonumber \\
& = \prod_{k \notin I} B_{j_{k}}(1) \int_{[0,1]} \ldots \int_{[0,1]} \Big( C_{I}(\mathbf{u}_{I}) - \prod_{k \in I} u_{k} \Big) \left[\prod_{k\in I} d \nu_{j_{k}}(u_{k}) \right], \label{step1.5:radulovic}
\end{align}
where the last equality follows from Fubini's theorem for signed measures; see the discussion at the end of p.~139 of \cite{Conway2012}. Since each $B_{j_{k}}$ is a function of bounded Hardy-Krause variation, Theorem~2 of \cite{AistleitnerDick2015} implies that it admits a Jordan decomposition. Consequently, Theorem 6.1.7 of \cite{Carter2000} can be applied to conclude that
\begin{align}
    &  \int_{[0,1]} \ldots \int_{[0,1]} \Big( C_{I}(\mathbf{u}_{I}) - \prod_{k \in I} u_{k} \Big) \left[\prod_{k\in I} d \nu_{j_{k}}(u_{k}) \right] \nonumber \\
    & = \int_{[0,1]^{|I|}} \Big( C_{I}(\mathbf{u}_{I}) - \prod_{k \in I} u_{k} \Big) \prod_{k\in I} B_{j_{k}}'(u_{k}) d \mathbf{u}_{I}, \label{step2:radulovic} 
\end{align}
where $B_{j_k}^\prime$ is the derivative of $B_{j_k}$. Furthermore,
\begin{align}
& \int_{[0,1]^{d}} \prod_{k=1}^{d} B_{j_{k}}(u_{k}) d(C-\Pi)(\mathbf{u}) \nonumber\\
& = \int_{[0,1]^{d}} \prod_{k=1}^{d} B_{j_{k}}(u_{k}) dC(\mathbf{u}) - \int_{[0,1]^{d}} \prod_{k=1}^{d} B_{j_{k}}(u_{k}) d\mathbf{u} \nonumber \\
& = \int_{[0,1]^{d}} \prod_{k=1}^{d} B_{j_{k}}(u_{k}) dC(\mathbf{u}) - \prod_{k=1}^{d} \left( \int_{0}^{1} B_{j_{k}}(u_{k})du_{k}\right) \nonumber \\
& = \int_{[0,1]^{d}} \prod_{k=1}^{d} B_{j_{k}}(u_{k}) dC(\mathbf{u}) = \rho_{\mathbf{j}}^{\mathcal{B}}(C). \label{step3:radulovic}
\end{align}
Combining \eqref{step1:radulovic}, \eqref{step1.5:radulovic}, \eqref{step2:radulovic}, and \eqref{step3:radulovic} yields the desired representation and completes the proof.
\end{proof}

\begin{remark}
Note that, in the bivariate case, the above Proposition~\ref{proposition:per-partes} coincides with Proposition~1 of \cite{McNeilNeslehovaSmith2026}, see also Theorem~1 in \cite{cuadras:2002}.
\end{remark}


\section{Proof of Theorem \ref{theorem:copula characterisation}}\label{sec:proof of theorem about copula characterisation}
 For each $C \in \mathcal{C}_{\text{cop}}^{d}$, write $\mu_{C}$ for the Borel probability measure on~$[0,1]^{d}$ with distribution function~$C$.
\begin{definition}
    Let $\mu_C$ be a probability measure on $[0,1]^{d}$ corresponding to a copula $C \in \mathcal{C}_{\text{cop}}^{d}$ and $\mathcal{B}$ be a $d$-integrable correlation basis. We say that $\mu_C$ is $\mathcal{B}$-determinate if it is uniquely determined by the sequence 
    \begin{equation*}
        \left( \int_{[0,1]^{d}} \prod_{k=1}^{d} B_{j_{k}}(u_{k}) d\mu_C(\mathbf{u}) : \mathbf{j} \in \mathbb{N}_{*}^{d} \right).
    \end{equation*}
\end{definition}
For the remainder of this section, suppose that $\mathcal{B}$ is some arbitrary but fixed $2(d-1)$-integrable correlation basis. In order to prove the desired implication of Theorem~$\ref{theorem:copula characterisation}$, it suffices to show that, for every $C \in \mathcal{C}_{\text{cop}}^{d}$, the measure $\mu_{C}$ is $\mathcal{B}$-determinate; this is  Proposition~\ref{proposition:muC is B-determinate} below. 

On the set $\mathcal{N}_{\text{cop}}^{d}=\{\mu_{C} : C \in \mathcal{C}_{\text{cop}}^{d}\}$, define an equivalence relation~$\sim_{\mathcal{B}}$ by declaring that $\mu_{C} \sim_{\mathcal{B}} \mu_{\widetilde{C}}$ if and only if for all $\mathbf{j} \in \mathbb{N}_{*}^{d}$,
\begin{equation*}
\rho_{\mathbf{j}}^{\mathcal{B}}(C) =\rho_{\mathbf{j}}^{\mathcal{B}}(\widetilde{C}).
\end{equation*}
The class of measures from $\mathcal{N}_{\text{cop}}^{d}$ that are equivalent to $\mu_C$ is denoted by $[\mu_{C}]_{\mathcal{B}}$. In the proof of Proposition~\ref{proposition:muC is B-determinate}, we will use the fact that $[\mu_C]_{\mathcal{B}}$ is convex, as stated in the following lemma.

\begin{lemma}\label{lem:2}
    For every $C \in \mathcal{C}_{\text{cop}}^{d}$, the equivalence class $[\mu_{C}]_{\mathcal{B}}$ is a convex set.
\end{lemma}
\begin{proof}
    Let $\mu_{C_{1}}, \mu_{C_{2}} \in [\mu_{C}]_{\mathcal{B}}$ and $\theta \in [0,1]$. Since the integral is linear with respect to the underlying measure, one has
    \begin{equation*}
        \int_{[0,1]^{d}} \prod_{k=1}^{d} B_{j_{k}}(u_{k})d(\theta \mu_{C_{1}} + (1-\theta)\mu_{C_{2}})(\mathbf{u}) = \theta \rho_{\mathbf{j}}^{\mathcal{B}}(C_1) + (1-\theta) \rho_{\mathbf{j}}^{\mathcal{B}} (C_2) 
        = \rho_{\mathbf{j}}^{\mathcal{B}}(C)
    \end{equation*}
    for all $\mathbf{j} \in \mathbb{N}_{*}^{d}$. Hence, $\theta \mu_{C_{1}} + (1-\theta)\mu_{C_{2}} \in [\mu_{C}]_{\mathcal{B}}$, proving that $[\mu_{C}]_{\mathcal{B}}$ is a convex set.
\end{proof}
Note that $\mu_{C}$ is $\mathcal{B}$-determinate if and only if $[\mu_{C}]_{\mathcal{B}} = \{\mu_{C}\}$. Let $C([0,1]^{d})$ denote the \textit{set} of all continuous real-valued functions on $[0,1]^{d}$. For $f \in C([0,1]^d)$, define the supremum norm by 
\begin{equation*}
\|f\|_{\infty} = \underset{\mathbf{u} \in [0,1]^{d}}{\text{sup}}|f(\mathbf{u})|.    
\end{equation*} 
In the literature, the notation $C([0,1]^{d})$ often refers to the normed space of continuous functions equipped with the supremum norm $\| \cdot \|_{\infty}$. In this paper, however, $C([0,1]^{d})$ denotes only the underlying set of continuous functions on $[0,1]^{d}$. This convention is adopted because, in the proof of Lemma~\ref{lemma:product-continuous-functions-dense-in-L1} given below, we will consider $C([0,1]^{d})$ endowed with different norms. Whenever $C([0,1]^{d})$ is viewed as a normed space, the norm will be explicitly stated. 

For $k \in \{1, \ldots, d\}$, let $\pi_{k}:[0,1]^{d} \rightarrow [0,1]$ denote the coordinate projection defined by $\pi_{k}(\mathbf{u})=u_{k}$. If $\mu_{C}$ is the probability measure associated with a copula $C \in \mathcal{C}_{\text{cop}}^{d}$, then, for each $k \in\{ 1, \ldots, d\}$, the push forward measure $\pi_{k}(\mu_{C})$ equals the Lebesgue measure~$\lambda_{1}$ on $[0,1]$. Furthermore, let $\mathcal{H}_{d}$ denote the vector space consisting of all finite linear combinations of functions of the form $\prod_{k=1}^{d}B_{j_{k}}$, that is,
\begin{equation*}
\mathcal{H}_{d} = \Biggl\{ \sum_{\mathbf{j} \in \mathbf{F}} a_{\mathbf{j}} \prod_{k=1}^{d}B_{j_{k}}(u_{k}): \mathbf{F} \subset \mathbb{N}_{0}^{d} \text{ is finite }, a_{\mathbf{j}} \in \mathbb{R}  \Biggr\}.
\end{equation*}
The set $\mathcal{H}_d$ is also referred to as the linear span  of the set 
\begin{equation}\label{eq:S}
        \mathcal{S} = \Biggl\{ \prod_{k=1}^{d} B_{j_k}: B_{j_k} \in \mathcal{B}, \mbox{ } \forall k \in\{1, \ldots,d\} \Biggr\},
\end{equation}
in notation $\mathcal{H}_{d} =\text{span}(\mathcal{S})$. The following remark will be used in the proof of Proposition~\ref{proposition:Hd is dense in L1}.

\begin{remark}\label{remark:H1 is dense in L2}
By Theorem 3.6-2(b) of \cite{Kreyszig1978}, $\mathcal{H}_{1}$ with 
\begin{equation*}
\mathcal{H}_{1} = \Biggl\{ \sum_{j \in \mathbf{F}} a_{j} B_{j}(u): \mathbf{F} \subset \mathbb{N}_{0} \text{ is finite }, a_{j} \in \mathbb{R}  \Biggr\}.
\end{equation*}
is dense in $\mathcal{L}^{2}([0,1], \lambda_{1})$. Consequently, for any $C \in \mathcal{C}_{\text{cop}}^{d}$ and any $k \in \{1, \ldots, d\}$, $\mathcal{H}_{1}$ is also dense in $\mathcal{L}^{2}([0,1], \pi_{k}(\mu_{C}))$, since $\pi_{k}(\mu_{C}) = \lambda_{1}$.
\end{remark}

As discussed in the proof of Lemma \ref{lemma:mean-square convergent representation of c}, the collection $\{ \prod_{k=1}^{d} B_{j_{k}} : \mathbf{j} \in \mathbb{N}_{0}^{d}\}$  forms a complete orthonormal system in $\mathcal{L}^{2}([0,1]^{d}, \lambda_{d})$. Therefore, by Theorem 3.6-2(b) of \cite{Kreyszig1978}, $\mathcal{H}_{d}$ is dense in $\mathcal{L}^{2}([0,1]^{d}, \lambda_{d})$. Proposition~\ref{proposition:Hd is dense in L1} below establishes that, for every $C \in \mathcal{C}_{\text{cop}}^{d}$, $\mathcal{H}_{d}$ is dense in $\mathcal{L}^{1}([0,1]^{d},\mu_{C})$. The argument requires the following preliminary Lemma~\ref{lemma:product-continuous-functions-dense-in-L1}. To state the lemma, we define the linear span $\mathcal{A}$ of products of continuous functions by
\begin{equation}\label{eq:A}
 \mathcal{A} = \text{span}\Biggl\{\prod_{k=1}^{d}f_{k}: f_{1}, \ldots, f_{d} \in C([0,1])\Biggr\}.  
\end{equation} 
\begin{lemma}\label{lemma:product-continuous-functions-dense-in-L1}
    For every copula $C \in \mathcal{C}_{\text{cop}}^{d}$, the linear span $\mathcal{A}$  in \eqref{eq:A} 
    is dense in $\mathcal{L}^{1}([0,1]^{d}, \mu_{C})$.
\end{lemma}
\begin{proof}
  Clearly, $\mathcal{A}$ is a subset of $\mathcal{L}^{1}([0,1]^{d}, \mu_{C})$. Furthermore, $\mathcal{A}$ is an algebra; see, e.g., Definition~7.28 of \cite{Rudin1976} for the latter. Since $\mathcal{A}$ contains all constant functions and the coordinate projections $\pi_{k}, k \in \{1, \ldots, d\}$, it follows that $\mathcal{A}$ vanishes at no point of $[0,1]^{d}$ and separates points on $[0,1]^{d}$; see, e.g., Definition~7.30 of \cite{Rudin1976}. Therefore, by Theorem~7.32 of \cite{Rudin1976}, $\mathcal{A}$ is dense in the space $C([0,1]^{d})$ equipped with the supremum norm $\|\cdot\|_{\infty}$. That is,
    \begin{equation}\label{closure A is dense in C[0,1]^d}
     \text{clo}\left(\mathcal{A}, \|\cdot\|_{\infty}\right) = C([0,1]^{d}),  
    \end{equation}
    where $\text{clo}(\mathcal{A}, \|\cdot\|_{\infty})$ denotes the closure of $\mathcal{A}$ with respect to the metric induced by the supremum norm $\|\cdot\|_{\infty}$. Note that this result is well-known in analysis and also appears in other sources, for example \cite[Ch.~III, \S~4, no.~4, p.~III.48]{Bourbaki2004}, which, however, uses more complicated terminology.
    
     Next, Lemma~1.33 of \cite{Kallenberg1997} implies that
    \begin{equation}\label{closure C[0,1]^d is dense in L1}
     \text{clo}\left(C([0,1]^{d}), \|\cdot\|_{\mathcal{L}^{1}(\mu_{C})}\right) = \mathcal{L}^{1}([0,1]^{d}, \mu_{C}).
    \end{equation}
    Let $f \in \mathcal{L}^{1}([0,1]^{d}, \mu_{C})$ and $\varepsilon > 0$ be arbitrary. By \eqref{closure C[0,1]^d is dense in L1}, there exists $g \in C([0,1]^{d})$ such that 
    \begin{equation*}
    \|f - g\|_{\mathcal{L}^{1}(\mu_{C})} < \frac{\varepsilon}{2}.
    \end{equation*}
    By \eqref{closure A is dense in C[0,1]^d}, there exists $a \in \mathcal{A}$ such that $\|a-g\|_{\infty} < \varepsilon/2$. Since $\mu_{C}$ is a probability measure,
    \begin{equation*}
        ||a-g||_{\mathcal{L}^{1}(\mu_{C})} \leq ||a-g||_{\infty} < \frac{\varepsilon}{2}.
    \end{equation*}
    Hence, by the triangle inequality
    \begin{equation*}
       ||f-a||_{\mathcal{L}^{1}(\mu_{C})} \leq ||f-g||_{\mathcal{L}^{1}(\mu_{C})} + ||g-a||_{\mathcal{L}^{1}(\mu_{C})}  < \varepsilon,
    \end{equation*}
  showing that  $\text{clo}(\mathcal{A}, \| \cdot \|_{\mathcal{L}^{1}(\mu_{C})}) = \mathcal{L}^{1}([0,1]^{d}, \mu_{C})$. 
\end{proof}

We are now in position to state and prove Proposition~\ref{proposition:Hd is dense in L1} by following the same general strategy as the proof of Theorem~3 in \cite{Petersen1982}.

\begin{proposition}\label{proposition:Hd is dense in L1}    
For every copula $C \in \mathcal{C}_{\text{cop}}^{d}$, $\mathcal{H}_{d}$ is dense in $\mathcal{L}^{1}([0,1]^{d}, \mu_{C})$.
\end{proposition}
\begin{proof} 

For any $f_{1}, \dots, f_{d} \in C([0,1])$ and $h_{1}, \dots, h_{d} \in \mathcal{H}_{1}$ where $\mathcal{H}_{1}$ is as in Remark~\ref{remark:H1 is dense in L2}, observe that $f_k,h_k \in \mathcal{L}^{2(d-1)}([0,1],\lambda_1)$ for all $k \in \{1,\dots, d\}$; this is because $f_k$ is bounded and $\mathcal{B}$ is $2(d-1)$-integrable. Consequently, by H\"older's inequality,
\begin{equation}\label{eq:products-in-L2}
\prod_{k \in I} f_k \prod_{k \in J} h_k \in \mathcal{L}^{2}([0,1]^{d}, \mu_{C}) \subset \mathcal{L}^{1}([0,1]^{d}, \mu_{C})
\end{equation}
for any arbitrary disjoint index sets $I,J \subseteq\{1,\dots, d\}$ whose union $I \cup J$ contains exactly $d-1$ elements. The above fact~\eqref{eq:products-in-L2} ensures that the $\mathcal{L}^{2}(\mu_C)$ norms appearing on the right-hand side of \eqref{Holder inequality in proposition:Hd is dense in L1} are finite. 
Now let us write
\begin{align*} 
    & \prod_{k=1}^{d}f_{k} - \prod_{k=1}^{d}h_{k} = (f_{1}-h_{1}) \prod_{k=2}^{d}f_{k} +\\
    & \sum_{l=2}^{d-1}(f_{l}-h_{l})\prod_{k_{1}=1}^{l-1}h_{k_{1}}\prod_{k_{2}=l+1}^{d}f_{k_{2}} + (f_{d}-h_{d})\prod_{k=1}^{d-1}h_{k},
\end{align*}
where the middle sum is interpreted as zero when $d=2$. Applying the triangle inequality to the above decomposition yields
\begin{multline*}
    \Big\| \prod_{k=1}^{d}f_{k} - \prod_{k=1}^{d}h_{k} \Big\|_{\mathcal{L}^{1}(\mu_{C})} \leq \Big\|(f_{1}-h_{1}) \prod_{k=2}^{d}f_{k}\Big\|_{\mathcal{L}^{1}(\mu_{C})} +  \\
 \sum_{l=2}^{d-1}\Big\|(f_{l}-h_{l})\prod_{k_{1}=1}^{l-1}h_{k_{1}}\prod_{k_{2}=l+1}^{d}f_{k_{2}}\Big\|_{\mathcal{L}^{1}(\mu_{C})} + \Big\|(f_{d}-h_{d})\prod_{k=1}^{d-1}h_{k}\Big\|_{\mathcal{L}^{1}(\mu_{C})}. 
\end{multline*}
By Hölder's inequality, the right-hand side is further bounded above by
\begin{multline}
    \Big\| f_{1}\circ \pi_{1} - h_{1} \circ \pi_{1} \Big\|_{\mathcal{L}^{2}(\mu_{C})} \cdot \Big\| \prod_{k=2}^{d} f_{k} \Big\|_{\mathcal{L}^{2}(\mu_{C})} + \\
    \sum_{l=2}^{d-1} \Big\|f_{l} \circ \pi_{l} -h_{l} \circ \pi_{l} \Big\|_{\mathcal{L}^{2}(\mu_{C})} \cdot \Big\| \prod_{k_{1}=1}^{l-1}h_{k_{1}}\prod_{k_{2}=l+1}^{d}f_{k_{2}}\Big\|_{\mathcal{L}^{2}(\mu_{C})} + \\
    \Big\| f_{d}\circ \pi_{d} - h_{d} \circ \pi_{d} \Big\|_{\mathcal{L}^{2}(\mu_{C})} \cdot \Big\| \prod_{k=1}^{d-1} h_{k} \Big\|_{\mathcal{L}^{2}(\mu_{C})}; \label{Holder inequality in proposition:Hd is dense in L1}
\end{multline}
this is possible in view of \eqref{eq:products-in-L2} and  the fact that, for each $k \in\{ 1, \ldots, d\}$, 
\begin{align}
     \Big \|f_{k} \circ \pi_{k} - h_{k} \circ \pi_{k} \Big \|^{2}_{\mathcal{L}^{2}(\mu_{C})} & = \int_{[0,1]^{d}} | f_{k} \circ \pi_{k}(\mathbf{u}) - h_{k} \circ \pi_{k}(\mathbf{u}) |^{2}d\mu_{C}(\mathbf{u}) \nonumber \\
    & = \int_{[0,1]}|f_{k}(t)-h_{k}(t)|^{2}d \pi_{k}(\mu_{C})(t) \nonumber\\
    & = \int_{[0,1]} |f_{k}(t) - h_{k}(t)|^{2}dt = \Big \|f_{k}  - h_{k} \Big \|^{2}_{\mathcal{L}^{2}(\lambda_{1})}. \label{pushforward identity in proposition:Hd is dense in L1} 
\end{align}
Let $\delta >0$ and fix nonzero functions $f_{1}, \ldots, f_{d} \in C([0,1])$. By Remark~\ref{remark:H1 is dense in L2}, we may recursively choose nonzero functions $h_{1}, \ldots, h_{d} \in \mathcal{H}_{1}$ such that
\begin{equation*}
   \Big\| f_{1} - h_{1} \Big\|_{\mathcal{L}^{2}(\lambda_{1})} \leq \frac{\delta}{d\Big\| \prod_{k=2}^{d} f_{k} \Big\|_{\mathcal{L}^{2}(\mu_{C})}},
\end{equation*}
and, for $l \in \{2, \ldots, d-1\}$,
\begin{equation*}
   \Big\|f_{l} -h_{l} \Big\|_{\mathcal{L}^{2}(\lambda_{1})} \leq \frac{\delta}{d\Big\| \prod_{k_{1}=1}^{l-1}h_{k_{1}}\prod_{k_{2}=l+1}^{d}f_{k_{2}}\Big\|_{\mathcal{L}^{2}(\mu_{C})}}, 
\end{equation*} 
while
\begin{equation*}
\Big\| f_{d} - h_{d} \Big\|_{\mathcal{L}^{2}(\lambda_{1})} \leq  \frac{\delta}{d\Big\| \prod_{k=1}^{d-1} h_{k} \Big\|_{\mathcal{L}^{2}(\mu_{C})}}.
\end{equation*}
Combining these inequalities with \eqref{Holder inequality in proposition:Hd is dense in L1} and \eqref{pushforward identity in proposition:Hd is dense in L1} one gets that for any fixed nonzero functions $f_1,\dots, f_d \in C([0,1])$, there exist nonzero functions $h_1,\dots, h_d \in \mathcal{H}_1$ so that
\begin{equation}\label{eq:prod-fk-prod-hk in proposition:Hd is dense in L1}
    \Big\| \prod_{k=1}^{d}f_{k} - \prod_{k=1}^{d}h_{k} \Big\|_{\mathcal{L}^{1}(\mu_{C})} \leq \delta.
\end{equation}
If at least one of $f_1,\ldots,f_d$ is identically zero, the same inequality~\eqref{eq:prod-fk-prod-hk in proposition:Hd is dense in L1} still holds by taking $h_1 \equiv \cdots \equiv h_d \equiv 0$.
For any $g \in \mathcal{L}^{1}([0,1]^{d}, \mu_{C})$ and any $\varepsilon > 0$, Lemma~\ref{lemma:product-continuous-functions-dense-in-L1} implies the existence of functions $f_{1,l}, \ldots, f_{d,l} \in C([0,1])$ and non-zero coefficients $a_{l} \in \mathbb{R}$, $l \in\{ 1, \ldots, m\}$, such that 
\begin{equation}\label{eq:g-approx-by-prod-fkl in proposition:Hd is dense in L1}
    \Big \| g - \sum_{l=1}^{m} a_{l} \prod_{k=1}^{d} f_{k,l} \Big \|_{\mathcal{L}^{1}(\mu_{C})} \leq \frac{\varepsilon}{2}
\end{equation}
Furthermore, by \eqref{eq:prod-fk-prod-hk in proposition:Hd is dense in L1}, for each $l \in\{ 1, \ldots, m\}$, there exist functions $h_{1,l},\ldots, h_{d,l} \in \mathcal{H}_1$ such that 
\begin{equation}\label{eq:prod-fkl-prod-hkl in proposition:Hd is dense in L1}
 \Big\| \prod_{k=1}^{d}f_{k,l} - \prod_{k=1}^{d}h_{k,l} \Big\|_{\mathcal{L}^{1}(\mu_{C})} \leq \frac{\varepsilon}{2|a_{l}|m}.   
\end{equation}
Combining \eqref{eq:g-approx-by-prod-fkl in proposition:Hd is dense in L1} and \eqref{eq:prod-fkl-prod-hkl in proposition:Hd is dense in L1}, we obtain
\begin{align*}
    & \Big\| g - \sum_{l=1}^{m} a_{l} \prod_{k=1}^{d} h_{k,l} \Big\|_{\mathcal{L}^{1}(\mu_{C})} \\
    & \leq \Big\| g - \sum_{l=1}^{m} a_{l} \prod_{k=1}^{d} f_{k,l} \Big\|_{\mathcal{L}^{1}(\mu_{C})} +  \Big\| \sum_{l=1}^{m} a_{l} \prod_{k=1}^{d} f_{k,l} - \sum_{l=1}^{m} a_{l} \prod_{k=1}^{d} h_{k,l} \Big\|_{\mathcal{L}^{1}(\mu_{C})} \\
    & \leq \Big\| g - \sum_{l=1}^{m} a_{l} \prod_{k=1}^{d} f_{k,l} \Big\|_{\mathcal{L}^{1}(\mu_{C})} + \sum_{l=1}^{m} |a_{l}| \cdot \Big \| \prod_{k=1}^{d} f_{k,l} - \prod_{k=1}^{d} h_{k,l} \Big\|_{\mathcal{L}^{1}(\mu_{C})} \\
    & \leq \varepsilon.
\end{align*}
Because $\sum_{l=1}^{m} a_{l} \prod_{k=1}^{d} h_{k,l} \in \mathcal{H}_d$, this shows that $\mathcal{H}_{d}$ is dense in $\mathcal{L}^{1}([0,1]^{d}, \mu_{C})$.
\end{proof}
The desired implication of Theorem~\ref{theorem:copula characterisation} follows directly from the following proposition. Although a more general version of Proposition~\ref{proposition:muC is B-determinate} was established by \cite[Theorem~1]{Douglas1964}, we include a detailed proof tailored to the copula setting.
\begin{proposition}\label{proposition:muC is B-determinate}
For every copula $C \in \mathcal{C}^{d}_{\text{cop}}$, the probability measure $\mu_{C}$ associated with $C$ is $\mathcal{B}$-determinate.  
\end{proposition}
\begin{proof}
Fix an arbitrary copula $C \in \mathcal{C}^{d}_{\text{cop}}$ and assume, for the sake of contradiction, that $C$ is not $\mathcal{B}$-determinate. Then there exist two distinct measures $\mu_{C_1}$ and $\mu_{C_2}$ in $[\mu_C]_{\mathcal{B}}$. By the convexity of $[\mu_C]_{\mathcal{B}}$, for any fixed $s \in (0,1)$ the following holds
    \begin{equation}\label{eq:mu-Ctilde-convex-combination}
        \mu_{\widetilde{C}} := s \mu_{C_{1}} + (1-s) \mu_{C_{2}} \in [\mu_{C}]_{\mathcal{B}}.
    \end{equation}
    In particular, 
    \[\mu_{\widetilde{C}} \geq s \mu_{C_{1}},\]
    which means that $\mu_{C_{1}}$ is absolutely continuous with respect to $\mu_{\widetilde{C}}$. By Lemma~5 of Chapter~3 in \cite{Pollard2002}, there exists a Radon-Nikodym derivative $\varphi_{C_1}$ satisfying 
        \begin{equation}\label{eq:mu-C1-Radon-Nikodym}
        \mu_{C_{1}}(E) = \int_{E} \varphi_{C_1}(\mathbf{u})d \mu_{\widetilde{C}}(\mathbf{u})
    \end{equation}
    for every Borel set $E \subseteq [0,1]^{d}$ as well as
    \begin{equation*}
        0 \leq \varphi_{C_1} \leq \frac{1}{s} \mbox{ } \mbox{ } \mbox{ } \mu_{\widetilde{C}}-\text{a.s.}
    \end{equation*}
    Consequently, $\varphi_{C_1}\in \mathcal{L}^{\infty}([0,1]^{d}, \mu_{\widetilde{C}})$. Let $\mathcal{L}^{1}_{*}([0,1]^{d}, \mu_{\widetilde{C}})$ denote the dual space of $\mathcal{L}^{1}([0,1]^{d}, \mu_{\widetilde{C}})$; for a definition of a dual space; see, e.g., p.~157 of \cite{Royden2010}). By definition, $\mathcal{H}_{d}$ is the linear span of the set $\mathcal{S}$ in \eqref{eq:S}. Moreover, Proposition~\ref{proposition:Hd is dense in L1} implies that $\mathcal{H}_{d}$ is dense in $\mathcal{L}^{1}([0,1]^{d}, \mu_{\widetilde{C}})$. Therefore, by the Hahn--Banach Theorem, any bounded linear functional on $\mathcal{L}^{1}([0,1]^{d}, \mu_{\widetilde{C}})$ is uniquely determined by its values on~$\mathcal{S}$; see, e.g., Corollary~11 of \cite{Royden2010}. In particular,
    \begin{equation}\label{eq:bounded linear functionals are uniquely determined by its values on S}
        \forall \Psi \in \mathcal{L}_{*}^{1}([0,1]^{d}, \mu_{\widetilde{C}}): \Psi_{|\mathcal{S}} = 0 \implies \Psi \equiv 0.
    \end{equation}
    Let us consider the specific functional $\widetilde{\Psi} \in \mathcal{L}^{1}_{*}([0,1]^{d}, \mu_{\widetilde{C}})$ defined for any $g \in \mathcal{L}^{1}([0,1]^{d},\mu_{\widetilde{C}})$ by
    \begin{equation*}
        \widetilde{\Psi}(g) = \int_{[0,1]^{d}}g(\mathbf{u})(1- \varphi_{C_1}(\mathbf{u})) d \mu_{\widetilde{C}}(\mathbf{u}).
    \end{equation*}
    The functional $\widetilde{\Psi}$ is clearly linear. Moreover, $\widetilde{\Psi}$ is a bounded functional since $\varphi_{C_1}\in \mathcal{L}^{\infty}([0,1]^{d}, \mu_{\widetilde{C}})$. Indeed, for any $g \in \mathcal{L}^{1}([0,1]^{d},\mu_{\widetilde{C}})$,
    \begin{equation*}
        |\widetilde{\Psi}(g)| \leq K \cdot \|g\|_{\mathcal{L}^{1}(\mu_{\widetilde{C}})},
    \end{equation*}
    with $K = 1 + \|\varphi_{C_{1}}\|_{\mathcal{L}^{\infty}(\mu_{\widetilde{C}})}$. Now, pick arbitrary $B_{j_1}, \ldots, B_{j_d} \in \mathcal{B}$. Then
    \begin{align*}
        & \widetilde{\Psi}\Big(\prod_{k=1}^{d} B_{j_k}\Big) = \int_{[0,1]^{d}} \prod_{k=1}^{d} B_{j_k}(u_{k})(1- \varphi_{C_{1}}(\mathbf{u})) d \mu_{\widetilde{C}}(\mathbf{u}) \\
        & = \int_{[0,1]^{d}} \prod_{k=1}^{d} B_{j_k}(u_{k})d \mu_{\widetilde{C}}(\mathbf{u}) - \int_{[0,1]^{d}} \prod_{k=1}^{d} B_{j_k}(u_{k})d \mu_{C_{1}}(\mathbf{u}) = 0,
    \end{align*}
    where the last equality follows from the fact that $\mu_{\widetilde{C}}$ and $\mu_{C_{1}}$ belong to the same equivalence class $[\mu_{C}]_{\mathcal{B}}$. By \eqref{eq:bounded linear functionals are uniquely determined by its values on S}, it follows that $\widetilde{\Psi} \equiv 0$. Consequently, $\varphi_{C_1} \equiv 1$ $\mu_{\widetilde{C}}$-almost surely. It then follows from \eqref{eq:mu-C1-Radon-Nikodym} that $\mu_{\widetilde{C}} = \mu_{C_{1}}$, contradicting  the fact that $\mu_{C_{1}} \neq \mu_{C_{2}}$ and $s \in (0,1)$, in view of~\eqref{eq:mu-Ctilde-convex-combination}.
\end{proof}

\section{Relationship between Basis Coefficients and Dependence Measures} 

In dimension $d=2$, the basis coefficients $ \rho_{\mathbf{j}}^{\mathcal{B}}(C)$ in Definition~\ref{def:basis_coeff} coincide with the basis correlations of \cite{McNeilNeslehovaSmith2026}. For a random pair $(X_1,X_2)$ with continuous margins $F_1$ and $F_2$, the latter are given, for any $\boldsymbol{j} = (j_1,j_2) \in \mathbb{N}^2$ as
\[
{\rm cor}\{B_{j_1}(F_1(X_1)),B_{j_2}(F_2(X_2))\}.
\]
Indeed, for $i \in \{1,2\}$, the probability integral transform $F_i(X_i)$ has a standard uniform distribution. Hence,
\begin{equation*}
\mathbb{E}(B_{j_i}(F_i(X_i))) = \int_0^1 B_{j_i}(u) du = 0, 
\end{equation*}
because correlation basis $\mathcal{B}$ is an orthogonal system in $\mathcal{L}^{2}([0,1],\lambda_1)$ and contains the constant function $B_0 \equiv 1$ by Definition~\ref{def:correlation_basis}. Moreover, by orthonormality, it holds that
\begin{equation}\label{eq:basis-function-variance-equals1}
{\rm var}(B_{j_i}(F_i(X_i))) = \int_0^1 B^2_{j_i}(u) du = 1.
\end{equation}
Furthermore, the joint distribution of $(F_1(X_1), F_2(X_2))$ is the unique copula $C$ of $(X_1,X_2)$, so that 
\[
{\rm cor}\{B_{j_1}(F_1(X_1),B_{j_2}(F_2(X_2))\} = \rho_{(j_1,j_2)}^{\mathcal{B}}(C).
\]
This explains why, in the bivariate case, $\rho_{(j_1,j_2)}^{\mathcal{B}}(C)$ is referred to as a basis correlation and studied as a measure of dependence in \cite{McNeilNeslehovaSmith2026}. Notably, when $\mathcal{B}$ are the shifted Legendre polynomials, $\rho_{(1,1)}^{\Lambda}(C) = {\rm cor}(F_1(X_1),F_2(X_2))$ is the well-known Spearman's correlation coefficient.

In higher dimensions, the situation is more complicated, starting from the fact that dependence measurement in itself is more complex and less well understood. For example, the raw basis coefficients are no longer necessarily meaningful measures of dependence. Before proceeding, we illustrate why in the following example.

\begin{example}\label{ex:order-1}
Consider the Fr\'echet--Hoeffding upper bound copula $M$. This copula represents the dependence structure of comonotonic random variables, that is, the strongest possible monotonic relationship; see, e.g., \cite{Joe:2015}. However, in odd dimensions, we find in the Appendix that
\[
\rho^\Lambda_{\boldsymbol{1}}(M) = \begin{cases}0, & \quad \text{when $d$ is odd,}\\
3^{d/2}/(d+1), & \quad \text{when $d$ is even.}
\end{cases}
\]
Similarly, for the cosine basis considered in \cite{McNeilNeslehovaSmith2026}, we can use Proposition~\ref{proposition:per-partes} to calculate that 
\begin{equation*}
    \rho_{\mathbf{1}}^{\Omega}(M)  = \begin{cases}
  0, &  \text{when } d \text{ is odd}, \\
  2^{-d/2} \dbinom{d}{d/2}, & \text{when } d \text{ is even}; \end{cases} 
    \end{equation*}
the details may again be found in the Appendix. \hfill$\Box$
\end{example}

Example~\ref{ex:order-1} shows that in odd dimensions, the basis coefficient of order $\boldsymbol{1}$ cannot distinguish between comonotonicity and independence, both for the Legendre and cosine basis. It turns out that in order to develop a meaningful measure of association lower-dimensional subsets must also be taken into account. In Proposition~\ref{proposition:Legendre-expansion-of-product-moment} below we explain how this is done in the Legendre case and how $\rho_{\boldsymbol{1}}^{\Lambda}(C)$ relates to the multivariate generalization $\varrho_d$ of the Spearman correlation coefficient proposed in Equation~(3.3.1) of \cite{Joe1990}. To this end, suppose that $\boldsymbol{X}=(X_1,\dots, X_d)$ is a random vector with continuous margins $F_1,\dots, F_d$ and a unique copula $C$. Again, as is well-known, $C$ is the joint distribution of the component-wise probability integral transform $(U_1,\dots, U_d) = (F_1(X_1),\dots, F_d(X_d))$. Joe's Spearman correlation coefficient is then defined as
\begin{align*}
\varrho_d(\boldsymbol{X}) & = \varrho_d(C) = \frac{\mathbb{E}(\prod_{j=1}^d U_j) - 2^{-d}}{(d+1)^{-1} - 2^{-d}}  = \frac{1}{(d+1)^{-1} - 2^{-d}} \Biggl\{ \int_{[0,1]^d} \prod_{i=1}^d u_i d C(\boldsymbol{u}) - 2^{-d} \Biggr\}.
\end{align*}
    
\begin{proposition}\label{proposition:Legendre-expansion-of-product-moment}
 Let $\boldsymbol{X}=(X_{1}, \ldots, X_{d})$ be a random vector with continuous marginal distribution functions $F_{1}, \ldots, F_{d}$ and a unique copula $C$. Set $(U_1,\dots, U_d) = (F_1(X_1),\dots, F_d(X_d))$ and let, for any $I \subseteq  \{1, \ldots, d\}$, $C_I$ denote the copula of the subvector $(U_i : i \in I)$ and $\boldsymbol{1}_{I}$ the $|I|$-dimensional vector of ones.  Then 
\begin{equation*}
\varrho_d(\boldsymbol{X}) =\frac{d+1}{2^{d}-(d+1)} \sum_{\substack{I \subseteq \{1,\ldots,d\} \\ |I| \ge 2}}
    3^{-|I|/2} \rho_{\boldsymbol{1}_{I}}^{\Lambda}(C_{I}). 
\end{equation*}
\end{proposition}
\begin{proof}
It suffices to prove that 
\begin{equation*}
\mathbb{E}\left[ \prod_{k=1}^{d} U_{k} \right]
= \frac{1}{2^d}
  \left(
    1 + \sum_{\substack{I \subseteq \{1,\ldots,d\} \\ |I| \ge 2}}
    3^{-|I|/2} \rho_{\boldsymbol{1}_{I}}^{\Lambda}(\boldsymbol{X}_{I})
  \right).
\end{equation*}
For each $k \in \{ 1, \ldots, d \}$ 
  \begin{equation*}
      U_{k} = \frac{1}{2} \left[ 1 + (2U_{k}-1) \right].
  \end{equation*}
  Multiplying these identities yields
  \begin{align}
      & \prod_{k=1}^{d} U_{k} = \frac{1}{2^{d}} \prod_{k=1}^{d}\left[ 1 + (2U_{k}-1) \right] = \frac{1}{2^{d}} \sum_{I \subseteq \{1, \ldots, d\}} \prod_{k \in I} (2U_{k}-1) \nonumber \\
      & = \frac{1}{2^{d}} \Big[ 1 + \sum_{\substack{ I \subseteq \{1,\ldots,d\}\\ I \neq \emptyset }} \prod_{k \in I} (2U_{k}-1) \Big], \label{eq:use of multinomial formula}
  \end{align}
  where the second equality follows from the multinomial formula; see Equation (B.6) of \cite{GenestNeslehovaRemillard2017}. Since the shifted Legendre polynomial of order one is given by $\Lambda_{1}(u) = \sqrt{3}(2u-1)$, it follows that, for every $I \subseteq \{1, \ldots, d\}$ with $|I| \geq 2$, 
  \begin{equation}\label{eq:Legendre correlation coefficient of order 1}
     \rho_{\boldsymbol{1}_{I}}^{\Lambda}(\boldsymbol{X}_{I}) = 3^{|I|/2} \mathbb{E} \left[ \prod_{k \in I} (2U_{k}-1) \right].
  \end{equation}
  Taking expectations in \eqref{eq:use of multinomial formula}, and using \eqref{eq:Legendre correlation coefficient of order 1} yields the desired identity.
\end{proof}

\section{Conclusion}\label{sec5}
In this paper, we showed that if $\mathcal{B}$ is a complete orthonormal system in $\mathcal{L}^{2}([0,1], \lambda_{1})$ consisting of $2(d-1)$-integrable functions and satisfying $B_0 \equiv 1$, then the sequence of basis coefficients~$\{\rho_{\boldsymbol{j}}^{\mathcal{B}}(C)\}_{\boldsymbol{j}\in \mathbb{N}^{d}_{*}}$ uniquely characterizes the underlying copula $C \in \mathcal{C}_{\text{cop}}^{d}$. This characterization can provide a theoretical foundation for the study of basis coefficients in high dimensions and inferential procedures based thereon. This is promising; for example, in the bivariate setting, these coefficients can detect complex non-monotonic dependence structures that may be missed by classical measures of association such as Pearson or Spearman correlation coefficient \citep{McNeilNeslehovaSmith2026}. 


\subsection*{Financial Disclosure}
Aibat Kossumov gratefully acknowledges support for this research from the Charles University Grant Agency (GA UK) under project no.~116126 and from the Canadian Statistical Sciences Institute (CANSSI) through the CANSSI Quebec Recruitment Scholarship. Johanna G. Ne\v{s}lehov\'a received funding from Natural Sciences and Engineering Research Council of Canada (RGPIN-2022-03614). Marek Omelka was supported by the Johannes Amos Comenius Programme (P JAC) project No. CZ.02.01.01/00/22\_008/0004605, Natural and anthropogenic georisks. 

\medskip
\noindent\includegraphics[width=3cm]{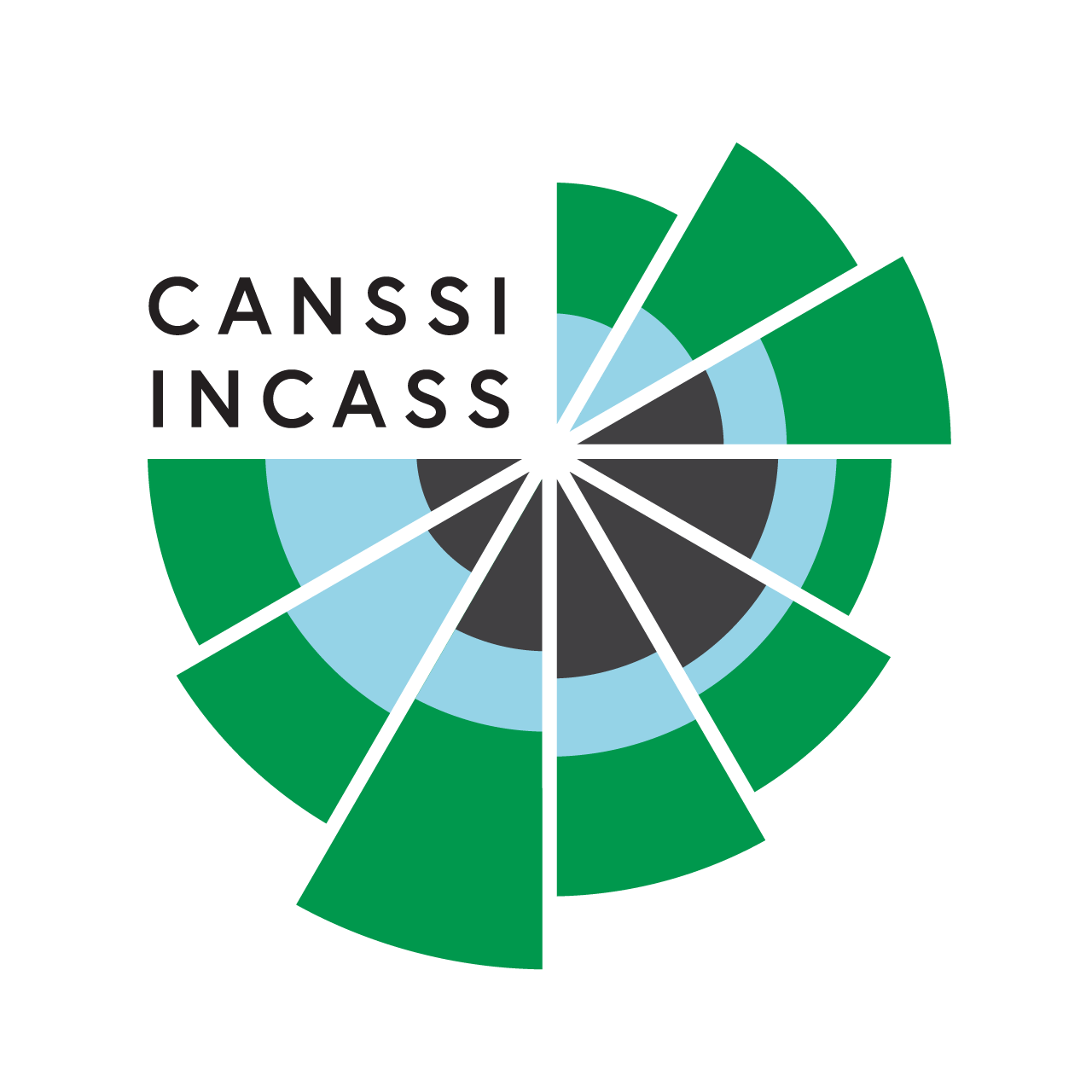}




\bibliographystyle{plainnat}
\bibliography{references}



\appendix

\renewcommand{\theequation}{A\arabic{equation}} 
\renewcommand{\theHequation}{appendix.A.\arabic{equation}} 

\section{Basis Coefficients under Comonotonicity}\label{appendix:basis coefficients under comonotonicity}
In this section, we compute the Legendre and cosine coefficients of order $\mathbf{1}$ for the comonotonic copula $M$. We begin with the Legendre coefficient. If $(U_{1}, \ldots, U_{d}) \sim M$, then 
\begin{equation*}
    U_{1} \overset{\text{a.s.}}{=} U_{2} \overset{\text{a.s.}}{=} \ldots \overset{\text{a.s.}}{=} U_{d}.
\end{equation*}
Therefore,
\begin{align*}
    & \rho_{\boldsymbol{1}}^{\Lambda}(M) = 3^{d/2} \mathbb{E} \Big[ \prod_{k=1}^{d}(2U_{k}-1) \Big] = 3^{d/2} \mathbb{E} \Big[ (2U_{1}-1)^{d} \Big] \\
    & = 3^{d/2} \int_{0}^{1} (2u-1)^{d}du = \frac{3^{d/2}}{2(d+1)}\left[ 1 - (-1)^{d+1} \right]  \\
    & =  \begin{cases}
  0, &  \text{when } d \text{ is odd}, \\
  3^{d/2}/(d+1), & \text{when } d \text{ is even}; \end{cases} 
\end{align*}
To compute the cosine coefficient of order $\boldsymbol{1}$ for the comonotonic copula $M$, we apply Proposition~\ref{proposition:per-partes} to obtain
\begin{align}
& \rho_{\mathbf{1}}^{\Omega}(M) \nonumber \\
& = \sum_{\substack{ I \subseteq \{1,\ldots,d\}\\ I \neq \emptyset }} (-1)^{|I|} \prod_{k \notin I} \Omega_{1}(1) \int_{[0,1]^{|I|}} \left( M_{I}(\mathbf{u}_{I}) - \prod_{k \in I} u_{k} \right) \prod_{k \in I} \Omega_{1}'(u_{k}) d \mathbf{u}_{I} \nonumber \\
& = \sum_{\substack{ I \subseteq \{1,\ldots,d\}\\ I \neq \emptyset }} 2^{d/2} (-\pi)^{|I|}  \int_{[0,1]^{|I|}} \left( M_{I}(\mathbf{u}_{I}) - \prod_{k \in I} u_{k} \right) \prod_{k \in I} \text{sin}(\pi u_{k}) d \mathbf{u}_{I}. \label{eq:rho1^Omega}
\end{align}
We now show that $\rho_{\mathbf{1}}^{\Omega}(M)$ doesn't attain the value~$1$ whenever~$d > 2$, and is equal to $0$ in odd dimensions.
\begin{proposition}\label{proposition:rho1^Omega M}
It holds that
\begin{equation*}
    \rho_{\mathbf{1}}^{\Omega}(M)  = \begin{cases}
  0, &  \text{when } d \text{ is odd}, \\
  2^{-d/2} \dbinom{d}{d/2}, & \text{when } d \text{ is even}. \end{cases} 
    \end{equation*}
\end{proposition}
\begin{proof}
 We use equation \eqref{eq:rho1^Omega} to compute $\rho_{\mathbf{1}}^{\Omega}(M)$. Fix a nonempty subset $I$ and write $m = |I|$. Observe that 
 \begin{equation*}
     \underset{k \in I}{\text{min }}u_{k} = \int_{0}^{1} \prod_{k \in I} \mathbf{1}\{t \leq u_{k}\} dt.
 \end{equation*}
 Therefore,
 \begin{align}
     & \int_{[0,1]^{m}} M_{I}(\mathbf{u}_{I}) \prod_{k \in I} \text{sin}(\pi u_{k}) d\mathbf{u}_{I} = \int_{[0,1]^{m}} \underset{k \in I}{\text{min }} u_{k} \prod_{k \in I} \text{sin}(\pi u_{k}) d\mathbf{u}_{I} \nonumber \\
     & =\int_{[0,1]^{m}} \int_{0}^{1} \prod_{k \in I} \mathbf{1}\{t \leq u_{k}\} \text{sin}(\pi u_{k}) dt d\mathbf{u}_{I} \nonumber \\
     & = \int_{0}^{1} \int_{[0,1]^{m}} \prod_{k \in I} \mathbf{1}\{t \leq u_{k}\} \text{sin}(\pi u_{k}) d\mathbf{u}_{I} dt \nonumber \\
     & = \int_{0}^{1} \prod_{k \in I} \left( \int_{t}^{1}  \text{sin}(\pi u_{k}) du_{k} \right) dt \nonumber \\
     & = \frac{1}{\pi^{m}} \int_{0}^{1} (1+ \text{cos}(\pi t))^{m}dt. \label{eq: first integral in proposition:rho1^Omega M}
 \end{align}
Also note that
\begin{align}
& \int_{[0,1]^{m}} \prod_{k \in I} u_{k} \prod_{k \in I} \text{sin}(\pi u_{k}) d \mathbf{u}_{I} = \left( \int_{0}^{1} u \mbox{ } \text{sin}(\pi u) du \right)^{m} = \frac{1}{\pi^{m}}. \label{eq: second integral in proposition:rho1^Omega M}
\end{align}
Combining \eqref{eq:rho1^Omega}, \eqref{eq: first integral in proposition:rho1^Omega M} and \eqref{eq: second integral in proposition:rho1^Omega M}, we obtain
\begin{align*}
    & \rho_{\boldsymbol{1}}^{\Omega}(M) = \sum_{m=1}^{d} \dbinom{d}{m} 2^{d/2} (-1)^{m} \int_{0}^{1} [(1+\text{cos}(\pi t))^{m}-1]dt \\
    & = 2^{d/2} \int_{0}^{1} \sum_{m=1}^{d} \dbinom{d}{m} (-1)^{m}  [(1+\text{cos}(\pi t))^{m}-1]dt \\
    & = 2^{d/2} \int_{0}^{1} \sum_{m=1}^{d} \dbinom{d}{m}(-1-\text{cos}(\pi t))^{m} dt \\
    & - 2^{d/2} \int_{0}^{1} \sum_{m=1}^{d} \dbinom{d}{m}(-1)^{m}dt \\
    & = 2^{d/2} \int_{0}^{1} (1-1-\text{cos}(\pi t))^{d}dt - 2^{d/2} \int_{0}^{1} (1-1)^{d}dt \\ 
    & = 2^{d/2} \int_{0}^{1} (-\text{cos}(\pi t))^{d}dt.
\end{align*}
If $d$ is odd, then the integrand is symmetric about $1/2$, and therefore 
\[\rho_{\boldsymbol{1}}^{\Omega}(M) = 0.\]
Now suppose that $d = 2r$ is even. Then
\begin{align*}
  & \rho_{\boldsymbol{1}}^{\Omega}(M) = 2^{r} \int_{0}^{1} \text{cos}(\pi t)^{2r}dt = \frac{2^{r}}{\pi} \int_{0}^{\pi} \text{cos}^{2r}(x)dx \\
  & = \frac{2^{r+1}}{\pi} \int_{0}^{\pi/2} \text{cos}^{2r}(x)dx = \frac{2^{r} \cdot \text{Beta}(1/2;r+1/2)}{\pi} = 2^{-r} \dbinom{2r}{r}.
\end{align*}
\end{proof}

\end{document}